\documentclass[a4paper]{amsart}
\usepackage[T1]{fontenc}
\usepackage{lmodern}
\usepackage{amssymb,mathtools}
\usepackage{microtype}
\usepackage[hidelinks]{hyperref}
\newtheorem{theorem}{Theorem}[section]
\newtheorem{lemma}[theorem]{Lemma}
\newtheorem{corollary}[theorem]{Corollary}
\newtheorem{observation}[theorem]{Observation}
\newtheorem{revisiontheorem}[theorem]{Theorem}
\theoremstyle{remark}
\newtheorem{remark}[theorem]{Remark}
\newcommand{\F}{\mathbb F}
\newcommand{\cF}{\mathcal F}
\newcommand{\cG}{\mathcal G}
\newcommand{\cM}{\mathcal M}
\newcommand{\cC}{\mathcal C}
\allowdisplaybreaks[2]
\title[Sunflowers and Friends: New Bounds via Quasi-Additivity]{Sunflowers and Friends: New Bounds via Quasi-Additivity}
\author{Simone Costa}
\address{Department of Civil, Environmental, Architectural Engineering and Mathematics, University of Brescia, Brescia, Italy}
\email{simone.costa@unibs.it}
\author{Stefano Della Fiore}
\address{Department of Information Engineering, University of Brescia, Brescia, Italy}
\email{stefano.dellafiore@unibs.it}
\subjclass[2020]{Primary 05D05; Secondary 05D40, 15A69}
\keywords{Sunflower-free families, local polynomial separators, support functionals, cap sets, quadratic zero-sums}
\hypersetup{pdfauthor={Simone Costa and Stefano Della Fiore},
 pdftitle={A weighted upper bound for sunflower-free families}}
\date{}
\begin{document}
\begin{abstract}
Let $s_k(n)$ be the maximum cardinality of a family of subsets of an
$n$-element set containing no sunflower with $k$ distinct members.
In this paper we prove that, for every $k\ge3$,
\[
 s_k(n)\le 1+\frac{(1+\rho_k)^n-1}{\gamma_k},\qquad
 \rho_k=\left(1-\frac2k\left(1-\frac2k\right)^{(k-2)/2}\right)^{1/k},
\]
where $\gamma_k>0$ depends only on $k$ and $\gamma_3=\rho_3=0.850449\ldots\,$.
The bound follows from a weighted inequality in which a maximal
member $A$ of the family contributes $x^{|A|}$ and any other member
contributes $\gamma_k x^{|A|}$. For antichains we give
a proof based on polynomial separators. {The same method gives an
exponential upper bound for families without weak ${\Delta}$-systems of any
fixed size $k\ge3$, with bases less than $1.760550$ for $k=3$ and
$1.879130$ for $k=4$.} For arbitrary families we
use {a quasi-additivity inequality for} Strassen's upper support functional. We also obtain bounds on
the size of ternary codes with prescribed separation properties.
In particular, we prove that a sequence in $\mathbb F_3^n$ of
length greater than ${(2/\rho_3)}(2+\rho_3)^n$ contains three terms on distinct
indices satisfying $xy+yz+zx=0$ coordinatewise.
\end{abstract}
\maketitle

\section{Introduction}

For a positive integer $n$, let $[n]=\{1,\ldots,n\}$, and put
$[0]=\varnothing$. A collection
of $k$ distinct sets $A_1,\ldots,A_k$ is a \emph{sunflower} if
$A_i\cap A_j$ is the same for every pair of distinct indices $i,j$.
We say that a family $\cF$ is \emph{$k$-sunflower-free} if no $k$ of
its members form a sunflower. We denote by $s_k(n)$ the maximum
cardinality of a $k$-sunflower-free family of subsets of $[n]$.

Erd\H{o}s and Szemer\'edi~\cite{ES} conjectured that, for every fixed
$k\ge3$, there exists a constant $c_k<2$ such that $s_k(n)\le c_k^n$
for all sufficiently large $n$. For $k=3$, the conjecture follows
from the connection with cap sets established by Alon, Shpilka and
Umans~\cite{ASU} and the result of Ellenberg and Gijswijt~\cite{EG},
based on the polynomial method of Croot, Lev and Pach~\cite{CLP}.
Naslund and Sawin~\cite{NS} gave a direct proof showing that
\[
 \limsup_{n\to\infty}s_3(n)^{1/n}\le\frac{3}{2^{2/3}}=1.889881\ldots\,.
\]
Subsequent improvements by Heged\H{u}s~\cite{H} and by Ahmadi and
Norouzi~\cite{AN} leave the exponential term unchanged. The conjecture
was proved for all $k\ge3$ by Buci\'c, He and Lee~\cite{BHL}, who
obtained
\begin{equation}\label{eq:BHL}
 s_k(n)\le 3\left(2-\frac{1}{16k^3}\right)^n.
\end{equation}
{In the related Erd\H{o}s--Rado problem~\cite{ER}, the sets have
bounded size and the ground set is arbitrary. A proof of the
Erd\H{o}s--Rado conjecture, based on the asymptotic spectrum of tensors,
was subsequently given in a preprint by OpenAI~\cite{OAI}.}

Put
\begin{equation}\label{eq:rho}
 \rho_k=\left(1-\frac2k\left(1-\frac2k\right)^{(k-2)/2}\right)^{1/k}.
\end{equation}
The second author obtained in~\cite{DF} the exponential base
$1+\rho_k$. In particular, for three petals,
\[
 \limsup_{n\to\infty}s_3(n)^{1/n}
 \le 1+\rho_3=1+\left(1-\frac{2}{3\sqrt{3}}\right)^{1/3}
 =1.850449506\ldots\,.
\]
For $k=4$ the base is $1.930604\ldots$. In general,
\[
 1+\rho_k\le 2-\frac{2}{ek^2},
 \qquad 1+\rho_k=2-\frac{2}{ek^2}+O(k^{-3}),
\]
improving the dependence on $k$ in~\eqref{eq:BHL}. Indeed,
$(1-2/k)^{(k-2)/2}=(1+2/(k-2))^{-(k-2)/2}\ge e^{-1}$, and the
inequality follows from the concavity of $u^{1/k}$. The asymptotic
expression follows by expanding~\eqref{eq:rho}.

Let $\cF\subseteq 2^{[n]}$ be a $k$-sunflower-free family. Suppose
first that $\cF$ is an antichain, i.e., no two distinct members are
comparable by inclusion. In this case we will show that
$|\cF|\le(1+\rho_k)^n$.
Since the sets of any given cardinality form an antichain, we obtain
\begin{equation}\label{eq:layers}
 s_k(n)\le(n+1)(1+\rho_k)^n.
\end{equation}
We show that the factor $n+1$ in~\eqref{eq:layers} can be replaced
by a constant depending only on $k$. More precisely, let
\[
 \gamma_k=\left(1-\frac{k-1}{k^{k/(k-1)}}\right)^{(k-2)/k}.
\]

\begin{theorem}\label{cardinality}
For every $k\ge3$ and $n\ge0$ we have
\[
 s_k(n)\le 1+\frac{(1+\rho_k)^n-1}{\gamma_k}.
\]
\end{theorem}

For $k=3$ we have $\gamma_3=\rho_3$. In particular,
we obtain $s_3(n)\le 1.176(1+\rho_3)^n$.

We will prove a weighted version of Theorem~\ref{cardinality}.
For $x>0$ and $\cF\subseteq 2^{[n]}$, let
\[
 w_x(\cF)=\sum_{A\in\cF}x^{|A|}
\]
and denote by $\cM=\cM(\cF)$ the family of inclusion-maximal members
of $\cF$. For $0<t<1$, put
\begin{equation}\label{param}
 \rho_k(t)=(1+t^k-t^{k-2})^{1/k},\qquad
 a_k(t)=\frac{t^{k-2}}{k\rho_k(t)^{k-1}}.
\end{equation}
{For $t_k=\sqrt{1-2/k}$, we have
$\rho_k=\rho_k(t_k)=\min_{0<t<1}\rho_k(t)$.}
{The derivative of $\rho_k(t)^k$ is $t^{k-3}(kt^2-k+2)$,
which is negative for $t<t_k$ and positive for $t>t_k$.}

\begin{theorem}\label{main}
Let $\cF\subseteq 2^{[n]}$ be a $k$-sunflower-free family, $k\ge3$ {and $n\ge0$}.
For every $0<t<1$ and $x\ge a_k(t)$ we have
\begin{equation}\label{weighted}
 w_x(\cM)+\gamma_k w_x(\cF\setminus\cM)\le (x+\rho_k(t))^n.
\end{equation}
\end{theorem}

If $\cF$ is an antichain, then $\cM=\cF$ and~\eqref{weighted} gives
\begin{equation}\label{antiweighted}
 w_x(\cF)\le (x+\rho_k(t))^n.
\end{equation}
On the other hand, even for $n=1$ the same inequality need not hold
for an arbitrary family. Indeed, for $\cF=\{\varnothing,\{1\}\}$ we
have $w_x(\cF)=1+x$, whereas $\rho_k(t)<1$. This example also shows
that the coefficient $\gamma_3$ in~\eqref{weighted} is best possible
when $t=1/\sqrt3$, since in this case~\eqref{weighted} reads
$x+\gamma_3\le x+\rho_3$.

\begin{proof}[Proof of Theorem~\ref{cardinality} assuming Theorem~\ref{main}]
{Since $1-\rho_k^k=(1-t_k^2)t_k^{k-2}=(2/k)t_k^{k-2}$, we have}
\[
 a_k(t_k)=\frac{1-\rho_k^k}{2\rho_k^{k-1}}\le\frac12,
\]
since $\rho_3^3>1/2$ and $\rho_k^k\ge1-2/k\ge1/2$ for $k\ge4$,
so $1-\rho_k^k\le\rho_k^k\le\rho_k^{k-1}$.
Taking $t=t_k$ and $x=1$ in~\eqref{weighted}
we get, for $\cF\ne\varnothing$,
\[
 \gamma_k|\cF|+1-\gamma_k
 \le\gamma_k|\cF|+(1-\gamma_k)|\cM|
 \le(1+\rho_k)^n,
\]
which proves the assertion.
\end{proof}

{We shall repeatedly use the following elementary observation.}

\begin{observation}\label{repeated}
Let $k\ge3$, let $\cF$ be $k$-sunflower-free, and let
$A_1,\ldots,A_k\in\cF$ have equal pairwise intersections. Then some set $C$ occurs at least
twice among the $A_i$, and $C\subseteq A_i$ for every $i$.
If $\cF$ is an antichain, then $A_1=\cdots=A_k$.
\end{observation}

If $A,B\in\cF$ and $A\subsetneq B$, however,
$(A,\ldots,A,B)$ is a nonconstant tuple with all pairwise intersections
equal. For related limitations of the slice rank method in the
sunflower problem see~\cite{KL}.

In Section~\ref{sec:local} we use {{Observation}~\ref{repeated}} to give a polynomial
proof of~\eqref{antiweighted}. {We also apply the same local
separator argument to weak ${\Delta}$-systems: collections of $k$ distinct
sets $A_1,\ldots,A_k$ for which $|A_i\cap A_j|$ is independent of
$i\ne j$. Write $G_k(n)$ for the maximum size of a family of subsets
of $[n]$ containing no such collection and
$\beta_k=\limsup_{n\to\infty}G_k(n)^{1/n}$.
{The cap-set capacity is
$\Theta=\limsup_{n\to\infty}r_{\mathrm{cap}}(n)^{1/n}$, where
$r_{\mathrm{cap}}(n)$ is the largest size of a subset of $\F_3^n$
with no three distinct elements summing to zero.}
Naslund~\cite{NaslundWeak} proved $\beta_3\le 2\Theta/3${. The}
bound of Ellenberg and
Gijswijt~\cite{EG} gives $\beta_3<1.836737$.
Kupavskii, Sagdeev and Zakharov~\cite[Theorem~5]{KSZ} proved
$\beta_k\le 2((1+\sqrt2)/2)^{-1/k}$ for all $k\ge3$.
By working on a translated cardinality layer and keeping the sizes
of the local restrictions fixed, we obtain the bound in
Theorem~\ref{weakdelta}, which improves these estimates for $k=3,4$.}

In Section~\ref{sec:tensor} we prove
Theorem~\ref{main} by adding the nonmaximal members of $\cF$ one at
a time, in order of nonincreasing cardinality. The point is that if
$A$ is the set just added, a tuple as above cannot contain $A$
exactly once. {The key new ingredient is a quasi-additivity inequality
for Strassen's upper support functional ({Theorem}~\ref{comparison}).
Unlike standard additivity, which applies to direct sums, this inequality
allows certain mixed terms: the new block contributes at least a fraction
$\gamma_k$ of its value, without any loss on the previously added blocks.}

In Section~\ref{sec:ternary} we consider some separation problems
for ternary codes. Two of them lead to the weights $x=2$ and $x=1/2$
in~\eqref{weighted}. For $x=2$ we also answer a question
raised in~\cite[Remark~6.7]{CDF} on the higher degree
Erd\H{o}s--Ginzburg--Ziv constant over $\F_3^n$
({Remark~\ref{quadratic}}).

\section{A polynomial proof for antichains}\label{sec:local}

{We prove~\eqref{antiweighted} by the approach originally proposed by
the second author in his \href{https://doi.org/10.5281/zenodo.25411724}{preprint}~\cite{DF}. Applied to the cardinality layers of a
$k$-sunflower-free family, the argument already gives~\eqref{eq:layers}.
For $k=3$ its exponential base $1+\rho_3=1.850449\ldots$ improves the
base $3/2^{2/3}$ of Naslund and Sawin~\cite{NS}. For every $k\ge3$,
the inequality $2/(ek^2)>1/(16k^3)$ shows that the bound
$1+\rho_k\le 2-2/(ek^2)$ improves the base in~\eqref{eq:BHL}.}

We first make a simple observation which will also be useful in the
proof of Theorem~\ref{main}. Fix $k$ and $t$ and write
\[
 a=a_k(t),\qquad \rho=\rho_k(t),
\]
with $a_k(t)$ and $\rho_k(t)$ as in~\eqref{param}.
It suffices to prove~\eqref{weighted} for $x=a$. Indeed, given
$S\subseteq[n]$, consider the family
\[
 \cF_S=\{A\setminus S:A\in\cF,\ S\subseteq A\}
\]
on $[n]\setminus S$. Clearly $\cF_S$ is $k$-sunflower-free.
Moreover, for every $A\in\cF$ containing $S$, the set $A\setminus S$
is maximal in $\cF_S$ if and only if $A$ is maximal in $\cF$.
Denote by $\omega(A)$ the {coefficient multiplying $x^{|A|}$ for} $A$ in~\eqref{weighted},
i.e., $\omega(A)=1$ if $A\in\cM$ and
$\omega(A)=\gamma_k$ otherwise. For $x=a+h$, $h\ge0$, we have
\begin{align*}
 \sum_{A\in\cF}\omega(A)x^{|A|}
 &=\sum_{S\subseteq[n]} h^{|S|}
    \sum_{\substack{A\in\cF\\ S\subseteq A}}
       \omega(A)a^{|A\setminus S|}\\
 &\le\sum_{S\subseteq[n]} h^{|S|}(a+\rho)^{n-|S|}
  =(x+\rho)^n,
\end{align*}
where the inequality follows by applying the bound at $a$ to
each $\cF_S$. The same argument applies to~\eqref{antiweighted},
since $\cF_S$ is an antichain whenever $\cF$ is.

\begin{remark}\label{coordinates}
One may also assign a different weight $x_j\ge a$ to each $j\in[n]$.
Replacing $h^{|S|}$ by $\prod_{j\in S}(x_j-a)$ in the above computation
gives
\[
 \sum_{A\in\cF}\omega(A)\prod_{j\in A}x_j
 \le\prod_{j=1}^n(x_j+\rho).
\]
\end{remark}

We now prove~\eqref{antiweighted}. For $H\subseteq[n]$ let
$\cF(H)=\{B\in\cF:B\subseteq H\}$. We identify each member of
$\cF(H)$ with its characteristic vector in $\{0,1\}^H$.
For $A\in\cF(H)$ denote by $d(A,H)$ the minimum degree of a
polynomial over $\mathbb Q$ which takes value one at $A$ and zero
at every other member of $\cF(H)$. Such a polynomial is usually
called a \emph{separator} of $A$ (see, e.g.,~\cite{GKR}).

There are two estimates on $d(A,H)$ that we need. In the first one
we fix $H$ and let $A$ vary. In the second one we fix $A$ and
consider $k$ sets $H$ whose pairwise intersections are equal to $A$.

\begin{lemma}\label{dimension}
For any family $\cF\subseteq 2^{[n]}$, any $H\subseteq[n]$ and
$0<z<1$, we have
\[
 \sum_{A\in\cF(H)}z^{d(A,H)}\le (1+z)^{|H|}.
\]
\end{lemma}

\begin{proof}
Let $N_r$ be the number of sets $A\in\cF(H)$ for which $d(A,H)\le r$.
The corresponding separators are linearly independent on $\cF(H)$.
{Let $X_j$ denote the indeterminate for coordinate $j\in H$.}
Every polynomial of degree at most $r$ on $\{0,1\}^H$ is a linear
combination of the monomials $\prod_{j\in J}X_j$ with $|J|\le r$. Hence
\[
 N_r\le\sum_{j=0}^{\min\{r,|H|\}}\binom{|H|}{j},
\]
and summation gives
\[
 \sum_{A\in\cF(H)}z^{d(A,H)}
 =(1-z)\sum_{r\ge0}N_rz^r
 \le\sum_{j=0}^{|H|}\binom{|H|}{j}z^j=(1+z)^{|H|}.
\]
\end{proof}

Recall that $A_1,\ldots,A_k$ have equal pairwise intersections if
and only if each element of $[n]$ belongs to either none, one or
all of the $A_i$. In order to check this condition, consider the
polynomial
\begin{equation}\label{separator}
 p_k(x_1,\ldots,x_k)=\frac{1}{(k-2)!}
 \prod_{j=2}^{k-1}(x_1+\cdots+x_k-j).
\end{equation}
On $\{0,1\}^k$ it vanishes precisely at the vectors of weights
$2,\ldots,k-1$ and takes value one at $(1,\ldots,1)$.

\begin{lemma}\label{degrees}
Let $\cF$ be a $k$-sunflower-free antichain and let $A\in\cF$.
{Let $R_1,\ldots,R_k$ be pairwise disjoint (possibly empty)
subsets of $[n]\setminus A$} and put $H_i=A\cup R_i$. Then
\begin{equation}\label{localdegree}
 \sum_{i=1}^k d(A,H_i)\le(k-2)|A|.
\end{equation}
\end{lemma}

\begin{proof}
Let {$\mathbf X_i=(X_{i,j})_{j\in H_i}$ be a block of
indeterminates, which we evaluate at} the characteristic vector of a
set $A_i\in\cF(H_i)$.
Since the $R_i$ are disjoint, an element outside $A$ belongs to at
most one of the $A_i$. It is therefore enough to use~\eqref{separator}
on the coordinates in $A$. More precisely, the polynomial
\[
 P({\mathbf X}_1,\ldots,{\mathbf X}_k)
 =\prod_{j\in A}p_k(X_{1{,j}},\ldots,X_{k{,j}})
\]
is the indicator of $(A,\ldots,A)$ on $\prod_i\cF(H_i)$.
Indeed, if $P$ is nonzero, the $A_i$ have equal pairwise intersections
and hence coincide, by {{Observation}~\ref{repeated}}. Their
common value is contained in $\bigcap_i H_i=A$ and must therefore
be $A$, since $\cF$ is an antichain.

Put $d_i=d(A,H_i)$ and let $\delta_A$ denote the indicator of $A$
on each $\cF(H_i)$. By the definition of $d_i$, there is a linear
functional $\ell_i$ on $\mathbb Q^{\cF(H_i)}$ such that
\[
 \ell_i(\delta_A)=1,\qquad
 \ell_i(q|_{\cF(H_i)})=0\quad\text{if }\deg q<d_i.
\]
Since $P({\mathbf X}_1,\ldots,{\mathbf X}_k)
=\prod_i\delta_A({\mathbf X}_i)$ on $\prod_i\cF(H_i)$,
we have $(\ell_1\otimes\cdots\otimes\ell_k)(P)=1$.
{For a multi-index $\alpha_i\in\mathbb Z_{\ge0}^{H_i}$,
write $\mathbf X_i^{\alpha_i}=\prod_{j\in H_i}X_{i,j}^{\alpha_{i,j}}$
and $|\alpha_i|=\sum_{j\in H_i}\alpha_{i,j}$.}
If $\deg P<\sum_i d_i$, every monomial $\prod_i {\mathbf X}_i^{\alpha_i}$ of
$P$ would satisfy
\[
 \sum_i|\alpha_i|<\sum_i d_i
 \quad\Longrightarrow\quad
 \ell_i({\mathbf X}_i^{\alpha_i})=0\ \text{for some }i,
\]
contradicting the preceding identity (the arguments of the functionals
are understood as restrictions). Thus $\sum_i d_i\le\deg P\le(k-2)|A|$.
\end{proof}

\begin{proof}[Proof of~\eqref{antiweighted}]
Fix $A\in\cF$ and assign each element of $[n]\setminus A$ independently
and uniformly at random to one of the $k$ sets $R_i$. We first
average over the $k$ indices. By the arithmetic-geometric mean
inequality and~\eqref{localdegree} in Lemma~\ref{degrees},
\begin{align*}
 \frac1k\sum_{i=1}^k \rho^{k(n-|H_i|)}t^{k d(A,H_i)}
 &\ge \rho^{\sum_i(n-|H_i|)}t^{\sum_i d(A,H_i)}\\
 &\ge \rho^{(k-1)(n-|A|)}t^{(k-2)|A|}.
\end{align*}
Here $\sum_i(n-|H_i|)=(k-1)(n-|A|)$. For every $H\supseteq A$,
\[
 \Pr(H_i=H)=\left(\frac1k\right)^{|H|-|A|}
 \left(\frac{k-1}{k}\right)^{n-|H|}.
\]
Taking expectations and multiplying by $k^{n-|A|}$ gives, with
$b=k\rho^{k-1}$,
\[
 b^{n-|A|}t^{(k-2)|A|}
 \le\sum_{H\supseteq A}((k-1)\rho^k)^{n-|H|}t^{k d(A,H)}.
\]
We can now sum over $A$ and apply Lemma~\ref{dimension} with $z=t^k$.
Since $ba=t^{k-2}$, we get
\begin{align*}
 b^n w_a(\cF)
 &\le\sum_{H\subseteq[n]}((k-1)\rho^k)^{n-|H|}
      \sum_{A\in\cF(H)}t^{k d(A,H)}\\
 &\le\big((k-1)\rho^k+1+t^k\big)^n
  =\big(k\rho^k+t^{k-2}\big)^n=b^n(a+\rho)^n.
\end{align*}
This proves the assertion for $x=a$. The general case follows from
the observation at the beginning of the section.
\end{proof}

\subsection*{\texorpdfstring{{Weak $\Delta$-systems}}{Weak delta-systems}}
{
We now apply Lemma~\ref{degrees} to weak $\Delta$-systems.
Identify subsets of $[n]$ with their characteristic vectors and let
$E_k(n)$ be the largest size of a subset of $\{0,1\}^n$ containing
no $k$ distinct words at a common pairwise Hamming distance. Since
\[
 d_H(A,B)=|A|+|B|-2|A\cap B|,
\]
the two forbidden configurations coincide on each cardinality layer.
Taking a largest layer of an extremal family in either problem gives
\[
 \frac{E_k(n)}{n+1}\le G_k(n)\le(n+1)E_k(n).
\]
In particular, $\beta_k=\limsup_{n\to\infty}E_k(n)^{1/n}$.
The advantage of working with $E_k(n)$ is that translations in the
binary cube preserve Hamming distances. This allows us to select a
convenient cardinality layer before applying the local separator lemma.
On such a layer, monomials of degree at most $d$ can be expressed in
terms of monomials of degree exactly $d$. By choosing balanced local
restrictions, we can exploit this sharper dimension estimate instead
of the estimate on the whole cube used in Lemma~\ref{dimension}.

\begin{theorem}\label{weakdelta}
For every $k\ge3$, put $\alpha=1-2/k$. Then
\begin{equation}\label{weakbound}
 \beta_k\le 2\exp\left(-\frac{2}{k}\operatorname{arsinh}
 \left(\frac{\alpha^{(k-2)/2}}{k}\right)\right).
\end{equation}
In particular, $\beta_3<1.760550$ and $\beta_4<1.879130$.
\end{theorem}

\begin{proof}
Let $1\le w\le m\le n$ be integers satisfying $w+k(m-w)\le n$,
and put $d=\lfloor\alpha w\rfloor$. We first establish the
finite-dimensional bound
\begin{equation}\label{weakfinite}
 \frac{E_k(n)}{2^n}\le k\frac{\binom{m}{d}}{\binom{m}{w}}.
\end{equation}

\emph{Reduction to a uniform family.}
Let $\cC\subseteq\{0,1\}^n$ be an extremal family for $E_k(n)$.
For a uniformly random vector $u\in\{0,1\}^n$, each $c+u$,
with $c\in\cC$, is uniformly distributed in the binary cube (addition
is modulo two). Hence
\[
 \mathbb E_u\left| (\cC+u)\cap\binom{[n]}{w}\right|
 =\sum_{c\in\cC}\Pr(|c+u|=w)
 =E_k(n)\frac{\binom{n}{w}}{2^n}.
\]
We can therefore choose a translate whose intersection $\cF$ with
the layer of weight $w$ satisfies
\begin{equation}\label{weaklayer}
 |\cF|\ge E_k(n)\frac{\binom{n}{w}}{2^n}.
\end{equation}
Since translations preserve Hamming distances, $\cF$ contains no
weak $\Delta$-system of size $k$. In particular, $\cF$ is a
$k$-sunflower-free antichain.

\emph{Balanced local restrictions.}
Fix $A\in\cF$ and choose pairwise disjoint sets
$R_1,\ldots,R_k\subseteq[n]\setminus A$ of size $m-w$, which is
possible by the constraint on $w$ and $m$. Put $H_i=A\cup R_i$.
All the $H_i$ have size $m$, and their pairwise intersections are
$A$. By Lemma~\ref{degrees},
\[
 \sum_{i=1}^k d(A,H_i)\le(k-2)w,
\]
so at least one of the $k$ degrees is at most
$d=\lfloor(k-2)w/k\rfloor$.
Choose the ordered collection $(R_1,\ldots,R_k)$ uniformly among
all such collections, and choose an index $I$ independently and
uniformly from $[k]$. For every collection, the conditional
probability that $d(A,H_I)\le d$ is at least $1/k$. By symmetry,
$H_I$ is uniform among the $m$-sets containing $A$. Consequently,
\begin{equation}\label{weaklocalcount}
 \left|\{H\subseteq[n]: A\subseteq H,\ |H|=m,\ d(A,H)\le d\}\right|
 \ge\frac1k\binom{n-w}{m-w}.
\end{equation}

\emph{Dimension on a uniform layer.}
Fix $H\subseteq[n]$ with $|H|=m$. Since
$\cF(H)\subseteq\binom{H}{w}$, we can refine the dimension count
in the proof of Lemma~\ref{dimension}. Write $X_S=\prod_{j\in S}X_j$.
For $S\subseteq H$ with $|S|\le d$, the following identity holds
on the layer $\binom{H}{w}$:
\begin{equation}\label{weakhomogeneous}
 \sum_{\substack{S\subseteq D\subseteq H\\ |D|=d}} X_D
 =\binom{w-|S|}{d-|S|}X_S.
\end{equation}
Indeed, at a set $B$ of size $w$, both sides vanish unless
$S\subseteq B$. If $S\subseteq B$, the left-hand side counts the
$d$-subsets of $B$ containing $S$. Since $d\le w$, the binomial
coefficient is nonzero. Thus, over $\mathbb Q$, the restrictions of
polynomials of degree at most $d$ to this layer are spanned by the
$\binom{m}{d}$ squarefree monomials of degree exactly $d$.
The separators of the members $A\in\cF(H)$ with $d(A,H)\le d$
are linearly independent on $\cF(H)$, since their restrictions
are distinct indicator functions. We conclude that
\begin{equation}\label{weakdimension}
 \left|\{A\in\cF(H): d(A,H)\le d\}\right|\le\binom{m}{d}.
\end{equation}

\emph{Double counting.}
{Let
\[
 \mathcal I=\{(A,H):A\in\cF,\ A\subseteq H\subseteq[n],\
                    |H|=m,\ d(A,H)\le d\}.
\]
By~\eqref{weaklayer}, \eqref{weaklocalcount} and \eqref{weakdimension}, we have
\begin{align*}
 \frac{E_k(n)}{k2^n}\binom nw\binom{n-w}{m-w}
 &\le \frac{|\cF|}{k}\binom{n-w}{m-w}\\
 &\le |\mathcal I|\le\binom nm\binom md.
\end{align*}
The identity
$\binom nw\binom{n-w}{m-w}=\binom nm\binom mw$ gives~\eqref{weakfinite}.}

\emph{Asymptotic optimization.}
Write $h(q)=-q\log q-(1-q)\log(1-q)$, with natural logarithms.
For fixed $0<q<1$, take
$m=\lfloor n/(k-(k-1)q)\rfloor$ and $w=\lceil qm\rceil$.
Then $w+k(m-w)\le n$ and, as $n\to\infty$,
\[
 \frac wm\to q,\qquad
 \frac mn\to\frac{1}{k-(k-1)q},\qquad
 \frac dm\to\alpha q.
\]
By Stirling's formula, taking $n$-th roots in~\eqref{weakfinite}
gives
\[
 \log(2/\beta_k)\ge
 \sup_{0<q<1}\frac{h(q)-h(\alpha q)}{k-(k-1)q}.
\]
To evaluate the supremum, put $r=(1-q)/q$ and $b=1-\alpha=2/k$.
The quotient becomes
\[
 \frac{N(r)}{1+kr},\qquad
 N(r)=\alpha\log\alpha+(r+b)\log(r+b)-r\log r.
\]
We have
\[
 N'(r)=\log\frac{r+b}{r},
\]
{and the identities $kb=2$ and $k\alpha=k-2$ give
\begin{equation}\label{weakstationary}
 \left(\frac{N(r)}{1+kr}\right)'
 =\frac{(1+kr)N'(r)-kN(r)}{(1+kr)^2}
 =-\frac{\log\!\bigl(\alpha^{k-2}r(r+b)\bigr)}{(1+kr)^2}.
\end{equation}
The derivative changes sign from positive to negative at the unique
$r_*>0$ with $r_*(r_*+b)=\alpha^{-(k-2)}$. At this point, with
$y=(r_*+b)/r_*$,
\begin{align*}
 \frac{y-1}{\sqrt y}
 &=\frac{b}{\sqrt{r_*(r_*+b)}}=b\alpha^{(k-2)/2},\\
 \sup_{r>0}\frac{N(r)}{1+kr}
 &=\frac{N'(r_*)}{k}
 =\frac{\log y}{k}
 =\frac2k\operatorname{arsinh}\!\left(\frac{\alpha^{(k-2)/2}}{k}\right).
\end{align*}
This proves~\eqref{weakbound}.}
The numerical bounds follow by taking $k=3,4$.
\end{proof}

In terms of the parameter $\rho_k$ in~\eqref{eq:rho}, the bound
in~\eqref{weakbound} reads
\[
 \beta_k\le 2\exp\left(-\frac{2}{k}\operatorname{arsinh}
 \left(\frac{1-\rho_k^k}{2}\right)\right).
\]
}

\section{The bound for arbitrary families}\label{sec:tensor}

{In this section we prove Theorem~\ref{main}. Let $k\ge3$ and
$n\ge0$, and let $\cF\subseteq 2^{[n]}$ be $k$-sunflower-free.}
Consider again two members $A\subsetneq B$ of $\cF$. The {$k$-}tuple
$(A,\ldots,A,B)$ has equal pairwise intersections, while
$(B,\ldots,B,A)$ does not. We will use this asymmetry by associating
a vector space to each set and considering the restriction of a
multilinear form to the sum of these spaces. The {quasi-additivity estimate} we need
when adding the space corresponding to $A$ is given in
{Theorem}~\ref{comparison} below.

\subsection{The upper support functional}

Let $T:V_1\times\cdots\times V_k\to\F$ be a multilinear form over
an arbitrary field $\F$, with each $V_i$ finite dimensional. In bases
$\mathcal B_1,\ldots,\mathcal B_k$, its support is
\[
 \Gamma=\{(v_1,\ldots,v_k)\in\mathcal B_1\times\cdots\times\mathcal B_k:
 T(v_1,\ldots,v_k)\ne0\}.
\]
For a probability vector $\theta=(\theta_1,\ldots,\theta_k)$,
Strassen's upper support functional~\cite{Strassen} (denoted by
$\zeta^\theta$ in~\cite[Definition~2.3]{CVZ}) is defined by
\begin{equation}\label{weightedphi}
 \log\Phi_\theta(T)=\inf_{\mathcal B_1,\ldots,\mathcal B_k}
 \max_{\pi\in\Delta(\Gamma)}\sum_{i=1}^k\theta_i H(\pi_i),
\end{equation}
where $\Delta(\Gamma)$ denotes the probability distributions on
$\Gamma$, $\pi_i$ is the $i$-th marginal, and $H$ is the entropy
with natural logarithms. We put $\Phi_\theta(0)=0$ and write
$\Phi=\Phi_{(1/k,\ldots,1/k)}$.

We use the following properties of Strassen's upper support functional,
valid over arbitrary fields~\cite[Section~2]{Strassen}; see also
\cite[Theorem~2.4; numbering as in the arXiv version]{CVZ}:
\begin{align*}
 \Phi_\theta(T|_{U_1\times\cdots\times U_k})&\le\Phi_\theta(T),\\
 \Phi_\theta(T\otimes T')&\le\Phi_\theta(T)\Phi_\theta(T'),\\
 \Phi_\theta(T\oplus T')&=\Phi_\theta(T)+\Phi_\theta(T'),\\
 \Phi_\theta(\langle r\rangle)&=r,
\end{align*}
where $\langle r\rangle$ is a diagonal form of size $r$ with nonzero
diagonal entries.
A support is \emph{oblique} if it is an antichain for some product
of total orders on the bases. It is \emph{tight} if the basis vectors
in each argument admit distinct integer labels whose sum is zero on
its support tuples. Labels in $\mathbb Z^d$ are equivalent to integer
labels, by taking a linear map injective on each finite set of labels.
Tight supports are oblique~\cite[Definition~4.1 and Remark~4.2]{CVZ}.
Strassen's theorem on oblique tensors~\cite[Theorem~2.19]{CVZ}
(see also~\cite[Section~5.2]{CLZ}) gives, in such bases,
\begin{equation}\label{obliqueentropy}
 \log\Phi_\theta(T)=\max_{\pi\in\Delta(\Gamma)}
 \sum_i\theta_i H(\pi_i).
\end{equation}
Moreover, $\Phi_\theta$ is multiplicative on oblique tensors.
For a general overview of support functionals, see~\cite[Section~9.3]{WZ}.
Over $\mathbb C$, Sakabe, Do\u{g}an and Walter~\cite[Theorem~I.1]{SDW}
recently established multiplicativity for arbitrary tensors by identifying
upper support functionals with quantum functionals. We use only the
above arbitrary-field results.

For the {quasi-additivity inequality} below we use the following dual
form of~\eqref{weightedphi} at uniform weights:
\begin{equation}\label{costuniform}
 \Phi(T)=\inf\frac1k\sum_{i=1}^k\sum_{v\in\mathcal B_i}c_i(v),
\end{equation}
where the infimum is over bases and positive numbers satisfying
\begin{equation}\label{admissible}
 T(v_1,\ldots,v_k)\ne0
 \quad\Longrightarrow\quad\prod_{i=1}^k c_i(v_i)\ge1.
\end{equation}
We call these numbers admissible costs.
This formula is a direct consequence of Strassen's optimality
criterion for marginal entropy~\cite[Proposition~2.1]{Strassen}; see
also~\cite[Lemma~4.11]{Zuiddam}, whose argument applies verbatim to
$k$ marginals. For fixed bases and $T\ne0$, let
\[
 h=\max_{\pi\in\Delta(\Gamma)}\frac1k\sum_i H(\pi_i).
\]
A distribution with marginals $(p_i)$ maximizes the marginal entropy
if and only if
\begin{equation}\label{entropycriterion}
  -\frac1k\sum_i\log p_i(v_i)\le\frac1k\sum_i H(p_i)
 \qquad((v_1,\ldots,v_k)\in\Gamma),
\end{equation}
with equality on the support of that distribution. {Here
$-\log 0=+\infty$.} For a maximizing
distribution the right-hand side equals $h$, so $c_i(v)=e^h p_i(v)$
are admissible and have sum $e^h$ in each argument (zero costs on unused
basis vectors may be replaced by arbitrarily small positive costs).
Conversely, for any admissible costs, let $L_i=\sum_v c_i(v)$.
Nonnegativity of relative entropy {with reference
distribution $c_i/L_i$} and~\eqref{admissible} give
\[
 \frac1k\sum_i H(\pi_i)
 \le\frac1k\sum_i\left(\log L_i-\sum_v\pi_i(v)\log c_i(v)\right)
 \le\log\left(\frac1k\sum_i L_i\right).
\]
{For the second inequality, admissibility gives
\[
 \sum_i\sum_v\pi_i(v)\log c_i(v)
 =\mathbb E_\pi\log\prod_i c_i(v_i)\ge0.
\]
Then Jensen's inequality bounds $\frac1k\sum_i\log L_i$ by
$\log(\frac1k\sum_i L_i)$.}
Taking the maximum over $\pi$ and the infimum over bases proves
\eqref{costuniform}; the zero form is immediate.

\subsection{\texorpdfstring{{Quasi-additivity of the upper support functional}}{Quasi-additivity of the upper support functional}}

Suppose $V_i=U_i\oplus W_i$ and let $T_U$ and $T_W$ be the
restrictions of $T$ to $\prod_i U_i$ and $\prod_i W_i$, respectively.
If all mixed terms vanish, Strassen's additivity gives
$\Phi(T)=\Phi(T_U)+\Phi(T_W)$. {We prove an asymmetric
quasi-additivity inequality that requires only the vanishing of the
terms with exactly one argument in its corresponding $W_i$.}

\begin{revisiontheorem}[{Quasi-additivity}]\label{comparison}
{Let $k\ge3$, let $\F$ have positive characteristic dividing $k-1$,
and let $T$ be a $k$-linear form on $\prod_i V_i$, where each
$V_i=U_i\oplus W_i$ is finite-dimensional over $\F$.}
Assume that, for every
$i\in[k]$, $T(v_1,\ldots,v_k)=0$ whenever $v_i\in W_i$ and
$v_j\in U_j$ for all $j\ne i$. {Then, with
$\gamma_k=(1-(k-1)/k^{k/(k-1)})^{(k-2)/k}$, we have}
\begin{equation}\label{comp}
 \Phi(T)\ge\Phi(T_U)+\gamma_k\Phi(T_W).
\end{equation}
\end{revisiontheorem}

\begin{proof}
If either restriction is zero, the inequality follows from monotonicity
and $\gamma_k<1$. Otherwise fix bases and admissible costs for $T$.
We will construct admissible costs for $T_U$ and $T_W$ whose sums, with the latter multiplied by
$\gamma_k$, add up to the original sum in each argument.

\emph{Choice of bases.} {In each argument we aim to obtain
disjoint pairs $w=u+d$ with $u\in U_i$, $d\in W_i$ and $c_i(w)<c_i(u)$,
while preserving admissibility and the total cost.}
Replacing a basis vector $v$ by a linear
combination of vectors of cost at most $c(v)$ preserves admissibility
by multilinearity, provided the resulting vectors form a basis.

{
Explicitly, if the replacement in argument $i$ is
$v'=\sum_\ell\lambda_\ell v_\ell$ and a tensor entry involving $v'$
is nonzero, at least one entry involving some $v_\ell$ with
$\lambda_\ell\ne0$ is nonzero. Keeping all the other arguments fixed,
\[
 c(v')\prod_{j\ne i}c_j(v_j)
 \ge c(v_\ell)\prod_{j\ne i}c_j(v_j)\ge1,
\]
where $c(v')=c(v)$. Thus such a basis exchange preserves both
admissibility and the total cost.\par}

Work in one argument, $V=U\oplus W$. Order its basis $(v_j)$ by
nondecreasing cost. {Set $U_0=\{0\}$ and
\[
 U_j=U\cap\langle v_1,\ldots,v_j\rangle,\qquad
 J=\{j:\dim U_j=\dim U_{j-1}+1\},\qquad
 u_j\in U_j\setminus U_{j-1}\quad(j\in J).
\]
The $u_j$ form a basis of $U$, and each $u_j$ has a nonzero
$v_j$-coefficient.}

{In decreasing order of $j$, replace} the pivot vectors $v_j$ by $u_j$, retaining
their costs. {Replacing the pivots in decreasing order ensures
that the earlier basis vectors in each expansion are still available.}
Relabeling, the basis has form
$(u_1,\ldots,u_r,w_1,\ldots,w_s)$, where $(u_i)$ is a basis of $U$ and
\[
 w_j=d_j+\sum_{i=1}^r\alpha_{ij}u_i,
 \qquad d_j\in W,
\]
with $(d_j)$ a basis of $W$. {Indeed, under $V/U\simeq W$,
the quotient basis $(w_j+U)_j$ maps to $(d_j)_j$.}
Write $a_i=c(u_i)$ and $b_j=c(w_j)$,
where $b_1\le\cdots\le b_s$.

Process the $w_j$ in order, writing their expansions in the current
basis of $U$. If $u_i$ is paired with $w_\ell=u_i+d_\ell$, $\ell<j$,
{replace $w_j$ by}
\[
 w_j-\alpha_{ij}w_\ell
 =(d_j-\alpha_{ij}d_\ell)+\sum_{h\ne i}\alpha_{hj}u_h.
\]
{This subtraction eliminates the component of $w_j$ along
the already paired vector $u_i$.}
{
It is an allowed exchange because
$b_\ell\le b_j$.\par}

For each remaining $u_i$ with $a_i\le b_j$, subtract
$\alpha_{ij}u_i$ from $w_j$. In the updated expansion,
\[
 \alpha_{ij}\ne0\quad\Longrightarrow\quad
 u_i\text{ is unpaired and }a_i>b_j.
\]

If all $\alpha_{ij}$ vanish, then $w_j\in W$. Otherwise choose
\[
 i_*\in\operatorname*{arg\,max}_{i:\alpha_{ij}\ne0}a_i,
 \qquad u_{i_*}\ \longleftarrow\ \sum_i\alpha_{ij}u_i,
\]
and pair the new $u_{i_*}$ with $w_j$. Its cost remains $a_{i_*}>b_j$.
{Only unpaired $u_i$ occur in this replacement, so earlier pairs
are preserved.}

{The choice of $i_*$ gives
\[
 \alpha_{i_*j}\ne0,\qquad
 \alpha_{ij}\ne0\Longrightarrow a_i\le a_{i_*},
\]
which ensure invertibility and admissibility, respectively.}
Every operation is invertible and uses only vectors of no larger
cost. The only changes to the projections onto $W$ are
$d_j\leftarrow d_j-\alpha_{ij}d_\ell$ with $\ell<j$; hence $(d_j)$
remains a basis of $W$.

The resulting basis consists of unpaired vectors in $U$ or $W$
and disjoint pairs $u,w=u+d$ with respective costs
{$c(u)=\lambda$ and $c(w)=z\lambda$},
where $0<z<1$. The bases of $U$ and $W$ consist of their unpaired
vectors and the respective $u$ and $d$ from these pairs.

\emph{Choice of costs.} Consider a nonzero entry
$T(u_1,\ldots,u_k)$. {Write $c_i(w_i)=z_i c_i(u_i)$ for paired
vectors, and} put $z_i=1$ for unpaired vectors. {For an unpaired $u_i$
put $w_i=u_i$. By the vanishing assumption,
\[
 T(u_1,\ldots,w_i,\ldots,u_k)=T(u_1,\ldots,u_k)\ne0
 \qquad(i\in[k]).
\]}
Admissibility of the {costs after the basis exchanges} therefore gives
\[
 z_i\prod_{j=1}^k {c_j(u_j)}\ge1\quad(i\in[k]){.}
\]
{Taking the geometric mean of these inequalities suggests the
following cost for each paired vector $u$}
\[
 c_U(u)={(\lambda^{k-1}\cdot z\lambda)^{1/k}=\lambda}
 z^{1/k}{.}
\]
Keep the costs of the unpaired vectors in $U$ and divide those of the
unpaired vectors in $W$ by $\gamma_k$.

{Preserving the weighted total cost of each pair determines
the cost of $d$ through}
\[
 {\gamma_k c_W(d)=\lambda+z\lambda-c_U(u).}
\]
{Writing} $R(z)=1+z-z^{1/k}\mathrel{{\ge}}{z>0}$
{gives}
\[
 c_W(d)=\frac{{\lambda}R(z)}{\gamma_k}.
\]

\emph{Admissibility for $T_U$.} {The geometric mean now gives}
\[
 {\prod_i c_{U_i}(u_i)
 =\prod_i\left(z_i\prod_j c_j(u_j)\right)^{1/k}\ge1.}
\]

\emph{Admissibility for $T_W$.} Consider a nonzero entry
$T(d_1,\ldots,d_k)$ and write $d_i=w_i-u_i$, with $w_i=d_i$
and $u_i=0$ for an unpaired vector. For $J\subseteq[k]$, put $v_i(J)=u_i$ if $i\in J$ and
$v_i(J)=w_i$ otherwise. By multilinearity,
\[
 T(d_1,\ldots,d_k)=\sum_{J\subseteq[k]}(-1)^{|J|}
 T(v_1(J),\ldots,v_k(J)).
\]
The hypothesis gives $T(u_1,\ldots,w_i,\ldots,u_k)=T(u_1,\ldots,u_k)$.

{Thus
\[
 \sum_{|J|\ge k-1}(-1)^{|J|}T(v_1(J),\ldots,v_k(J))
 =(-1)^{k-1}(k-1)T(u_1,\ldots,u_k)=0,
\]}
since $\operatorname{char}\F$ divides $k-1$. There is therefore a
$J$ with $|J|\le k-2$ and $T(v_1(J),\ldots,v_k(J))\ne0$.
{Since this entry is nonzero, every $u_i$ with $i\in J$
is a paired basis vector. Hence
\[
 \prod_{i=1}^k c_i(v_i(J))\ge1.
\]}

For $0<z<1$, we have $R(z)\ge z$ and
\[
 R(z)\ge\min_{0\le y\le1}R(y)
 =1-\frac{k-1}{k^{k/(k-1)}}=:m_k.
\]
{Indeed, $R'(y)=1-y^{-(k-1)/k}/k$ changes sign from negative to
positive at $y_*=k^{-k/(k-1)}$, where $y_*^{1/k}=ky_*$.}

For this $J$, the new costs satisfy
\[
 \frac{c_{W_i}(d_i)}{c_i(v_i(J))}\ge
 \begin{cases}
 m_k/\gamma_k,&i\in J,\\
 1/\gamma_k,&i\notin J.
 \end{cases}
\]
Indeed, for paired vectors the ratios are $R(z)/\gamma_k$ and
$R(z)/(z\gamma_k)$, respectively; unpaired vectors can occur only
for $i\notin J$. By original admissibility and $0<m_k<1$,
\[
 \prod_i c_{W_i}(d_i)
 \ge\frac{m_k^{|J|}}{\gamma_k^k}\prod_i c_i(v_i(J))
 \ge\frac{m_k^{k-2}}{\gamma_k^k}=1.
\]
{Using only $|J|\le k$ in the cost comparison gives the
coefficient $m_k$. The vanishing assumption already ensures a nonzero
summand with $|J|\le k-1$. If the summand with $J=[k]$ is nonzero, then
the identity $T(u_1,\ldots,w_i,\ldots,u_k)=T(u_1,\ldots,u_k)$ shows
that each term with $J=[k]\setminus\{i\}$ is also nonzero.
The cancellation in characteristic dividing $k-1$ gives $|J|\le k-2$
and hence the coefficient $m_k^{(k-2)/k}>m_k$.}

Both sets of new costs are therefore admissible. Writing
$\mathcal B_{U_i}$ and $\mathcal B_{W_i}$ for the resulting bases of
$U_i$ and $W_i$, we obtain
\begin{align*}
 \Phi(T_U)+\gamma_k\Phi(T_W)
 &\le\frac1k\sum_{i=1}^k\left(
 \sum_{u\in\mathcal B_{U_i}}c_{U_i}(u)
 +\gamma_k\sum_{d\in\mathcal B_{W_i}}c_{W_i}(d)\right)\\
 &=\frac1k\sum_{i=1}^k\sum_{v\in\mathcal B_i}c_i(v).
\end{align*}
Taking the infimum over the original bases and admissible costs
proves~\eqref{comp}.

\end{proof}

\subsection{Proof of the weighted bound}

\leavevmode{We apply {Theorem}~\ref{comparison} using the following forms.}

\begin{lemma}\label{localform}
{Fix an integer $k\ge3$, a real $t\in(0,1)$, and a prime field
$\F$ of characteristic dividing $k-1$. Put $a=a_k(t)$ and
$\rho=\rho_k(t)$. There are symmetric $k$-linear forms
$T_s:V_s^k\to\F$ for positive integers $s$, where $V_s=U_s\oplus W_s$
is finite-dimensional, with the following properties.}
\begin{enumerate}
 \item[(i)] {$T_s$} vanishes whenever $h$ arguments belong to {$U_s$} and
 the remaining $k-h$ to {$W_s$}, for $2\le h\le k-1$.
 \item[(ii)] {The restrictions {$T_{U_s}=T_s|_{U_s^k}$ and
 $T_{W_s}=T_s|_{W_s^k}$}
 are tight and have $\Phi$-values $P_s>0$ and $K_s>0$,
 respectively.}
 \item[(iii)] There are admissible costs {for $T_s$} with sum
 {$L_s$} in each argument. {With $k,t$ and $\F$ fixed,}
 {\[
  \frac{P_s}{K_s}\longrightarrow a,\qquad
  \frac{L_s}{K_s}\longrightarrow a+\rho
  \qquad\text{as }s\to\infty.
 \]}
\end{enumerate}
\end{lemma}

\begin{proof}[Proof of Theorem~\ref{main} {assuming Lemma~\ref{localform}}]
{For $\cF=\varnothing$ the left-hand side is zero, and for
$n=0$ with $\cF\ne\varnothing$ both sides are one. Fix $0<t<1$,
put $a=a_k(t)$ and $\rho=\rho_k(t)$, and choose a prime field
$\F$ with characteristic dividing $k-1$. Fix $s$ and suppress
its index on $T,V,U,W,P,K,L$. For $A\subseteq[n]$ let
$\mathbf 1_A(j)$ be $1$ if $j\in A$ and $0$ otherwise.}
To each $A\subseteq[n]$ associate the space
\[
 V_A=\bigotimes_{j=1}^n {E}_{\mathbf 1_A(j)},\qquad {E}_1=U,\quad {E}_0=W.
\]
We have $V^{\otimes n}=\bigoplus_{A\subseteq[n]}V_A$. For a family
$\cG$ denote by $T_{\cG}$ the restriction of $T^{\otimes n}$ to
$\bigoplus_{A\in\cG} V_A$ in each argument and write $T_A$ for
$T_{\{A\}}$.

{On pure tensors $v_i=\bigotimes_j v_{ij}$ with
$v_{ij}\in E_{\mathbf 1_{A_i}(j)}$,
\[
 T^{\otimes n}(v_1,\ldots,v_k)
 =\prod_{j=1}^n T(v_{1j},\ldots,v_{kj}).
\]
By (i), a factor with between $2$ and $k-1$ arguments in $U$
vanishes. If such a coordinate exists, the product formula gives $T^{\otimes n}(v_1,\ldots,v_k)=0$ for every choice of pure tensors $v_i\in V_{A_i}$. Since pure tensors span each $V_{A_i}$, multilinearity gives the same equality for arbitrary $v_i\in V_{A_i}$. Taking the contrapositive gives}
\begin{equation}\label{blockvanishing}
 T^{\otimes n}|_{V_{A_1}\times\cdots\times V_{A_k}}\ne0
 \quad\Longrightarrow\quad
 \sum_{i=1}^k\mathbf1_{A_i}(j)\in\{0,1,k\}\quad(j\in[n]).
\end{equation}
The condition on the right is equivalent to equality of all pairwise
intersections {since a coordinate belonging to at least two
sets and missing another lies in some but not all pairwise
intersections}. Moreover, up to a reordering of the factors,
$T_A=T_U^{\otimes |A|}\otimes T_W^{\otimes(n-|A|)}$.
By (ii), {the restrictions are tight and hence oblique.}
{In a product basis, concatenating the labels of the factors
gives distinct labels whose sum is zero on the product support, so
each intermediate tensor product is tight.}
{Thus}
Strassen's multiplicativity theorem~\cite[Theorem~2.19
in the arXiv version]{CVZ}
{gives}
\[
 \Phi(T_A)=P^{|A|}K^{n-|A|}.
\]
{A nonzero restriction to a tuple of maximal blocks
forces the corresponding sets to have equal pairwise intersections by}~\eqref{blockvanishing}{.}
{Since $\cM$ is a $k$-sunflower-free antichain,
{Observation}~\ref{repeated}} {then forces these sets
to coincide. Hence}
$T_{\cM}=\bigoplus_{A\in\cM}T_A$ and, by Strassen's additivity theorem,
\[
 \Phi(T_{\cM})=\sum_{A\in\cM}P^{|A|}K^{n-|A|}.
\]

List $\cF\setminus\cM=\{A_1,\ldots,A_q\}$ in nonincreasing order
of cardinality and put $\cG_j=\cM\cup\{A_1,\ldots,A_j\}${,
with $\cG_0=\cM$}. {A member of $\cM$ cannot be properly
contained in $A_j$. Each previously added $A_i$ is distinct from
$A_j$ and has size at least $|A_j|$. Hence}
\[
 B\in\cG_{j-1}\quad\Longrightarrow\quad B\not\subseteq A_j.
\]
{For $B_1,\ldots,B_{k-1}\in\cG_{j-1}$,
\eqref{blockvanishing} and Observation~\ref{repeated} give
\[
 T^{\otimes n}|_{V_{B_1}\times\cdots\times V_{B_{k-1}}\times V_{A_j}}\ne0
 \quad\Longrightarrow\quad
 \exists C\in\cG_{j-1}\ \text{with}\ C\subseteq A_j.
\]
Indeed, $A_j$ occurs only once, so the repeated set $C$ lies in
$\cG_{j-1}$. This contradicts the preceding exclusion.}
{By symmetry of $T^{\otimes n}$, the same vanishing holds
with $V_{A_j}$ in any argument. By multilinearity it extends to
$\bigoplus_{B\in\cG_{j-1}}V_B$ in each of the other arguments.}
{This verifies the vanishing assumption of}
{Theorem}~\ref{comparison} on the spaces $\bigoplus_{B\in\cG_{j-1}}V_B$
and $V_{A_j}$. {Their direct sum is the space defining
$T_{\cG_j}$, and the characteristic of $\F$ divides $k-1$.}
{Quasi-additivity therefore gives}
\[
 \Phi(T_{\cG_j})-\Phi(T_{\cG_{j-1}})
 \ge\gamma_k P^{|A_j|}K^{n-|A_j|}.
\]
{Summing the increments gives the first inequality below.
The last three inequalities use, respectively, monotonicity under
restriction, submultiplicativity under tensor products, and
the cost formula~\eqref{costuniform} with the admissible costs
from Lemma~\ref{localform}(iii). \begin{align*}
 \Phi(T_{\cM})+\gamma_k\sum_{j=1}^q\Phi(T_{A_j})
 &\le \Phi(T_{\cM})
     +\sum_{j=1}^q\bigl[\Phi(T_{\cG_j})-\Phi(T_{\cG_{j-1}})\bigr]\\
 &=\Phi(T_{\cF})
   \le\Phi(T^{\otimes n})\le\Phi(T)^n\le L^n .
\end{align*}
Substituting the block values gives
\[
 \sum_{A\in\cM}P^{|A|}K^{n-|A|}
 +\gamma_k\sum_{A\in\cF\setminus\cM}P^{|A|}K^{n-|A|}\le L^n.
\]}
{Dividing by $K^n$ gives
$w_{P_s/K_s}(\cM)+\gamma_k w_{P_s/K_s}(\cF\setminus\cM)
\le (L_s/K_s)^n$. With $n$ and $\cF$ fixed, take $s\to\infty$
in (iii). The weights are polynomials in $P_s/K_s$, so this proves}
\eqref{weighted} for $x=a$. The argument at the beginning of Section~\ref{sec:local}
concludes the proof and also gives the coordinate weights of
Remark~\ref{coordinates}.
\end{proof}

\subsection{Construction of the multilinear form}

\begin{proof}[Proof of Lemma~\ref{localform}]
{Keep $k,t$ and $\F$ fixed as in the lemma.}

Let $s,m$ be positive integers. {Write}
$I=(i_1,\ldots,i_{k-1})\in[s]^{k-1}$.
{
{With} ${\mathcal E}_0=\{b_I:I\in[s]^{k-1}\}$ and
${\mathcal E}_r=\{e_{r,i,j}:i\in[s],\ j\in[m]\}$ for $1\le r\le k-1$,
the bases are
\[
 \mathcal B_U=\{a_I:I\in[s]^{k-1}\},\qquad
 \mathcal B_W={\mathcal E}_0\sqcup\bigsqcup_{r=1}^{k-1}{\mathcal E}_r.
\]\par}
Put $P=s^{k-1}$ and $M=sm$. Thus $\dim U=P$ and
$\dim W=P+(k-1)M$.

{
To attain the limits required by the lemma, it suffices to make
$(L-P)/K$ approach $\rho$ and $P/K$ approach $a$.}
{The ratio $P/K$ gives the weight $x$ in the bound. We choose
$M/P=m/s^{k-2}$ to attain these limits. In the second rule
below, the entry with $b_I$ contributes to the support of $T_W$.
Making the corresponding entry with $a_I$ equal to it gives}
\[
 T({a_I-b_I},e_{1,i_1,j},\ldots,e_{k-1,i_{k-1},j})=1-1=0.
\]
{This cancellation will be used in the basis for the upper bound on
$\Phi(T)$.}

We define $T$ by listing its nonzero entries, up to permutations
of the arguments. For every $I$ and $j\in[m]$, put
\begin{align}
 T(a_I,\ldots,a_I)&=1,\qquad
 T(a_I,b_I,\ldots,b_I)=(-1)^{k-2},\label{rule1}\\
 T(a_I,e_{1,i_1,j},\ldots,e_{k-1,i_{k-1},j})
 &=T(b_I,e_{1,i_1,j},\ldots,e_{k-1,i_{k-1},j})=1.\label{rule2}
\end{align}

{
Here and below the same basis is used in each argument, and all
entries not specified by these rules or their permutations are zero.
The prescriptions are consistent because the indicated types of
basis tuples are disjoint; multilinear extension then defines a
unique symmetric form $T:V^k\to\F$.\par}

To see the connection with~\eqref{separator}, identify $a_I$ with
$1$ and $b_I$ with $0$. The values of $p_k$ {over $\mathbb Q$}
{on the Boolean cube} at weights $0,1,k$ are
$(-1)^{k-2}(k-1),(-1)^{k-2},1$, respectively. Reducing these integer
values modulo the characteristic gives precisely~\eqref{rule1}.
In particular, every nonzero entry contains either zero, one or
$k$ vectors of $U$, proving (i) {by multilinearity}.

The restriction to $U$ is diagonal of size $P$, so it is tight and
$\Phi(T_U)=P$ by normalization. The only nonzero
entries of the restriction to $W$ are the permutations of
\[
 (b_I,e_{1,i_1,j},\ldots,e_{k-1,i_{k-1},j}).
\]

{
For $T_U$, one can see tightness directly by
assigning distinct integer labels $q(I)$ in the first $k-1$
arguments and labels $-(k-1)q(I)$ in the last; these labels sum to
zero on the diagonal. The restriction to $W$ instead uses the
Cartesian indexing above: the tuple contains precisely one vector
from each of ${\mathcal E}_0,\ldots,{\mathcal E}_{k-1}$, with the index
$i_r$ determined by $I$ and the same $j$ in every auxiliary group.\par}

To see that this support is tight, let $f_r$ be the $r$-th unit
vector in $\mathbb Z^{k-1}$ and assign the labels
\[
 b_I\longmapsto (I,0),\qquad
 e_{r,i,j}\longmapsto(-i f_r,\eta_r j),
 \qquad
 \eta_r=\begin{cases}
  1 & r<k-1,\\
  -(k-2) & r=k-1.
 \end{cases}
\]
These labels are injective, and on every support tuple their sum is
$(I-\sum_r i_r f_r,\,j\sum_r\eta_r)=0$.

{
Indeed, the first $k-1$ components of the labels distinguish the
$b$-vectors (all components positive) from the auxiliary vectors
(exactly one negative component). For the latter, they determine
$r$ and $i$; the last component determines $j$ since $\eta_r\ne0$.
Thus no two basis vectors have the same label. The identity
$I=\sum_r i_r f_r$ and the choice $\sum_r\eta_r=0$ give the claimed
cancellation. For example, when $k=3$ the labels of
$b_{(i_1,i_2)},e_{1,i_1,j},e_{2,i_2,j}$ are respectively
$(i_1,i_2,0),(-i_1,0,j),(0,-i_2,-j)$.
Because the same labels are used in each argument, their sum remains
zero under any permutation. These are integer labels, not elements
of the field $\F$.\par}

{Choose $I\in[s]^{k-1}$, $j\in[m]$, and a permutation of the
$k$ arguments independently and uniformly. Each support tuple determines
these choices uniquely. In a fixed argument, each of the $k$ groups
$\mathcal E_0,\ldots,\mathcal E_{k-1}$ occurs with probability $1/k$.
Conditional on its group, the vector is uniform on the $P$ members of
$\mathcal E_0$ or the $M$ members of $\mathcal E_r$ for $r\ge1$.}
Under the uniform distribution on this support the marginals are
identical{. Denoting the common marginal by $p$, we have}
\[
 {p(b_I)=\frac1{kP},\qquad
 p(e_{r,i,j})=\frac1{kM}.}
\]
{
{Thus, on each support tuple,}
\[
 {-\frac1k\sum_{i=1}^k\log p(v_i)}
 \mathrel{{=}}\log k+\frac1k\log P+\frac{k-1}{k}\log M
 \mathrel{{=}}H(p){.}
\]\par}
Strassen's optimality criterion
\eqref{entropycriterion} therefore gives the maximizing distribution.

By~\eqref{obliqueentropy},
\begin{equation}\label{K}
 \Phi(T_W)=K=k(PM^{k-1})^{1/k},
\end{equation}
which proves (ii).

It remains to find a basis in which the sum of the costs for $T$
is small. To this end replace $b_I$ by $w_I=a_I-b_I$ for all $I$.

{
The new basis $\{a_I,w_I,e_{r,i,j}\}$ of $V$ is obtained by an
invertible change, since $b_I=a_I-w_I$. Note that $w_I$ is not in
$W$. This causes no difficulty: the restriction values have already
been computed in their own tight bases, whereas the infimum
in~\eqref{costuniform} for the full form allows arbitrary bases of
$V$.\par}

{By the cancellation from~\eqref{rule2},} the only nonzero entries involving $e$-vectors are the
ones with $a_I$ in~\eqref{rule2}. For the remaining entries, write
$T(a_I^{k-h},w_I^h)$ for evaluation on $k-h$ copies of $a_I$ and
$h$ copies of $w_I$. By multilinearity and~\eqref{rule1},
\begin{align*}
 T(a_I^{k-h},w_I^h)
 &=\sum_{\ell=0}^h(-1)^\ell\binom h\ell
 T(a_I^{k-\ell},b_I^\ell)\\
 &=1-\binom h{k-1}
 =\begin{cases}
 1,&0\le h\le k-2,\\
 0,&h=k-1,k,
 \end{cases}
\end{align*}
where $\binom h{k-1}=0$ for $h<k-1$ and $k=1$ in $\F$.
{The only contributing indices in the sum are $\ell=0$ and
$\ell=k-1$, with the latter having sign
$(-1)^{k-1}(-1)^{k-2}=-1$.}

Entries with different indices $I$ and no $e$-vectors remain zero.
{Give all auxiliary vectors the same cost and fix}
$c(w_I)=t^2${. For $c(a_I)>c(w_I)$, the product
$c(a_I)^{k-h}c(w_I)^h$ decreases with $h$, so the tightest
constraint among the surviving entries of this type is at $h=k-2$.
Impose equality there and on the entries containing auxiliary vectors}
\[
 {c(a_I)^2c(w_I)^{k-2}=1,\qquad c(a_I)c(e_{r,i,j})^{k-1}=1.}
\]
{This gives}
\[
 c(a_I)=t^{-(k-2)},\qquad c(e_{r,i,j})=t^{(k-2)/(k-1)}.
\]
{Now $c(a_I)>c(w_I)$, so every surviving entry of either
type has cost product at least one.}
{
These exhaust the nonzero entries: expansion of each $w_I$ in the
original basis cannot introduce new index patterns beyond the two
rules, and the patterns involving $w_I$ and auxiliary vectors cancel.
There are $P$ vectors of each of the first two types and $(k-1)M$
of the auxiliary type.\par}
The sum in each argument is
\begin{equation}\label{L}
 L=P(t^{-(k-2)}+t^2)+(k-1)Mt^{(k-2)/(k-1)}.
\end{equation}

{
In particular,~\eqref{costuniform} gives $\Phi(T)\le L$; equality
is not needed. We have therefore computed the two restriction
values exactly while obtaining an upper bound on the full form.\par}

Finally, put $D=t^{-(k-2)}+t^2-1=\rho^k/t^{k-2}$ and
${\tau}=t^{(k-2)/(k-1)}$. By~\eqref{K} and~\eqref{L},
\[
 \frac{L-P}{K}
 =\frac{PD+(k-1)M{\tau}}{k(PM^{k-1})^{1/k}}
 \ge (D{\tau}^{k-1})^{1/k}=\rho{.}
\]
{By AM--GM, equality holds precisely when $M/P=D/\tau$.}

{For the sequence take $T_s$
to be the form constructed with $m=m_s=\lceil s^{k-2}D/{\tau}\rceil$,
and set $P_s=P$, $K_s=K$ and $L_s=L$ for that form.}
{Using
\[
 \frac{\tau}{D}=\frac{t^{k(k-2)/(k-1)}}{\rho^k},
\]
we obtain}
\begin{align*}
 {y_s}
 &\mathrel{{=}}{\frac{m_s}{s^{k-2}},
      \qquad 0\le y_s-D/\tau<s^{-(k-2)}},\\
 \frac{{P_s}}{{K_s}}
 &\mathrel{{=}}{\frac1{k y_s^{(k-1)/k}}}
 \longrightarrow \frac1k\left(\frac{{\tau}}{D}\right)^{(k-1)/k}
 =\frac{t^{k-2}}{k\rho^{k-1}}=a,\\
 {\frac{L_s-P_s}{K_s}}
 &\mathrel{{=}}
 {\frac{D+(k-1)\tau y_s}{k y_s^{(k-1)/k}}
       \longrightarrow (D\tau^{k-1})^{1/k}=\rho.}
\end{align*}
{Adding the two limits gives $L_s/K_s\to a+\rho$.}
\end{proof}

\begin{remark}
One cannot in general replace $\gamma_k$ by one
in~\eqref{comp}, even if both restrictions have tight support.
Indeed, for the forms just constructed, $(L-P)/K\to\rho<1$.
Consequently, for $s$ large enough,
$\Phi(T)\le L<P+K=\Phi(T_U)+\Phi(T_W)$.
\end{remark}

\section{Applications to ternary codes}\label{sec:ternary}

Let $Q=\{0,1,2\}$ and let $\cC\subseteq Q^n$ be a ternary code
{of length $n\ge1$}.
Given three codewords $u,v,w\in\cC$, we say that a coordinate $i$
\emph{separates} them if the column $(u_i,v_i,w_i)$ belongs to a
prescribed set of triples. We assume that this set is invariant
under permutations and contains no constant triple. For instance,
by $001$ we mean any of the three permutations of $(0,0,1)$.

For a fixed choice of separating columns, let $W(n)$ be the largest
size of a code in which every three distinct words are separated
in some coordinate{. Table~\ref{tab:relations} gives the six cases.
{For $R\in\{\mathrm I,\mathrm{II},\mathrm{III},\mathrm{IV},\mathrm{VI}\}$,
let $W_R(n)$ denote this maximum in case $R$.}
In case V write $W_{\mathrm V}^{(0)}(n)$ and $W_{\mathrm V}^{(1)}(n)$
for the maxima with $012$ excluded and included, respectively.}

\begin{table}[htbp]
\caption{{Separating columns for the six cases.}}\label{tab:relations}
\centering
\begin{tabular}{clc}
\hline
Case & Separating types $aab$, $a\ne b$ & $012$ \\
\hline
I   & $001,002,112$         & no     \\
II  & $001,002,112$         & yes    \\
III & $001,002,110,112$     & yes    \\
IV  & $001,002,110,221$     & yes    \\
V   & $001,002,112,221$     & either \\
VI  & $001,002,110,112,220$ & yes    \\
\hline
\end{tabular}
\end{table}

The binary case in which only $110$ separates is precisely the
sunflower problem. Indeed, three sets have equal pairwise
intersections if and only if their characteristic vectors have no
column of type $110$. {In particular, $W(n)$ in this binary case
is $s_3(n)$. We treat case I by an entropy argument and cases III, V
and VI by Theorem~\ref{main}.}

{Take two distinct codewords $u,v$. The three concatenations
$(u,u)$, $(u,v)$ and $(v,u)$ are distinct. In the first block they give
the triple $(u,u,v)$, and in the second they give $(u,v,u)$. Each block
therefore contains only two distinct words. To guarantee separation
in such a block, we first find a subcode that also separates triples
$(u,u,v)$ with $u\ne v$.}
In each row of Table~\ref{tab:relations} there is a bijection
$h:Q\to\{0,1,2\}$ such that
\[
 a\ne b,\quad aab\text{ does not separate}
 \quad\Longrightarrow\quad h(a)<h(b).
\]
For example, the increasing orders $2,1,0$ for I--III and VI, and
$1,2,0$ for IV--V, have this property. If $u\ne v$ and $(u,u,v)$
is not separated, then $h(u_i)\le h(v_i)$ for all $i$, with strict
inequality somewhere. Hence $\sum_i h(u_i)<\sum_i h(v_i)$.
{In a code of size $W(n)$, a largest class $\mathcal D$ of
words with the same sum $\sum_i h(u_i)$ has at least $W(n)/(2n+1)$
members. In $\mathcal D$, every triple of words that are not all
equal has a separating coordinate.}

{Concatenating $r=\lfloor N/n\rfloor$ words of $\mathcal D$
and padding with zeros gives a code of length $N$, since some
block of any triple of distinct words contains words that are
not all equal. Since $r/N\to1/n$,}
{\[
 \liminf_{N\to\infty}W(N)^{1/N}
 \ge \left(\frac{W(n)}{2n+1}\right)^{1/n}.
\]
Taking the limit superior over $n$ on the right proves that
$\lim_{n\to\infty}W(n)^{1/n}$ exists. We call this limit the
\emph{capacity}.}

\subsection{An entropy bound for case I}

For case I we give a direct bound. Let $H$ denote the entropy with
natural logarithms and put
\[
 F(u)=2^u\exp H(u,1-u),\qquad 0\le u\le1.
\]

\begin{theorem}\label{ternaryentropy}
{For every $n\ge1$ we have $W_{\mathrm I}(n)\le(2n+1)B^n$, where}
\[
 B=\max_{0\le p\le1}\min\{F(p),F(p/2)\}<2.683447.
\]
\end{theorem}

\begin{proof}[Proof of Theorem~\ref{ternaryentropy}]
{Let $(\delta_a)_{a\in Q}$ be the canonical basis of $\mathbb Q^Q$.
For a trilinear form $T$ on $\mathbb Q^Q$, write $T(a,b,c)$ for
$T(\delta_a,\delta_b,\delta_c)$.}
Let $e_j$ denote the indicator of the letter $j${. We seek a form
$T(x,y,z)=e_0(x)+g(x,y)+g(x,z)$ with $g(x,0)=0$. This gives a five-entry
support when $e_0$ and the two coefficient functions of $x$ in the
$e_1,e_2$ expansion of $g(x,\cdot)$ form a basis.}
{Write $g(x,y)=-v(x)e_1(y)-w(x)e_2(y)$. The entries}
$T(0,0,1)={1-v(0)}$ {and}
$T(0,0,2)={1-w(0)}$ {must vanish, giving
$v(0)=w(0)=1$. For $112$, the entries}
$T(2,1,1)={-2v(2)}$ {and}
$T(1,1,2)={-v(1)-w(1)}$ {must vanish, giving
$v(2)=0$ and $v(1)+w(1)=0$.
Taking $v(1)=w(2)=1$ gives}
$v=(1,1,0)$ and $w=(1,-1,1)$, viewed as functions on $Q$.
Consider the tensor over $\mathbb Q$ given by
\[
 T(x,y,z)=e_0(x)-v(x)(e_1(y)+e_1(z))-w(x)(e_2(y)+e_2(z)).
\]
Its diagonal is $(1,-2,-2)$. The form is symmetric in $y,z${.}
It therefore vanishes on all permutations of $001,002,112$.
{Take a class $\mathcal D$ of size at least $W_{\mathrm I}(n)/(2n+1)$
as above. {Let $U_{\mathcal D}$ be the span of the basis vectors
$\delta_u=\bigotimes_{i=1}^n\delta_{u_i}$ for $u\in\mathcal D$.}
In $T^{\otimes n}$ every entry on $\mathcal D^3$ off the
diagonal has a vanishing factor at a separating coordinate. The
diagonal entries are products of $1$ and $-2$ and are nonzero.}
For every probability vector $\theta$ of length three{, diagonal
normalization gives $\Phi_\theta(T^{\otimes n}|_{U_{\mathcal D}^3})
=|\mathcal D|$. By monotonicity and submultiplicativity} we get
\[
 {\frac{W_{\mathrm I}(n)}{2n+1}\le|\mathcal D|}
 \le\Phi_\theta(T^{\otimes n})\le\Phi_\theta(T)^n.
\]

In the bases of functions $(e_0,v,w)$, $(1,e_1,e_2)$ and
$(1,e_1,e_2)$, where $1$ denotes the constant function, the
support consists of the five triples
\[
 (0,0,0),\quad (1,1,0),\quad (1,0,1),\quad (2,2,0),\quad (2,0,2).
\]
For the multilinear form one takes the corresponding dual bases.
{In the five support triples, $0,1,2$ are the positions in
each of these ordered bases.}
This support $\Gamma$ is tight: the labels $(0,-1,-2)$ in the first
argument and $(0,1,2)$ in each of the other two sum to zero on
$\Gamma$. By{~\eqref{obliqueentropy}, $\log\Phi_\theta(T)$ is
the maximum of $\sum_i\theta_i H(\pi_i)$ over $\pi\in\Delta(\Gamma)$ in
these bases. The objective is affine in $\theta$ and concave in $\pi$,
so we may interchange the two optimizations by} the minimax identity for tight three-tensors
(\cite[Theorem~4.4 and Corollary~4.5]{CVZ}; see also
\cite[Theorems~6 and~57, with $\xi=(1,1,1)$]{CLZ}){. For a fixed
$\pi$, the minimum over the simplex of weights $\theta$ is
$\min_i H(\pi_i)$, so}
\[
 \inf_\theta\log\Phi_\theta(T)
 =\max_{\pi\in\Delta(\Gamma)}\min_i H(\pi_i).
\]
Swapping the last two arguments or simultaneously swapping the
indices $1$ and $2$ preserves the support. By concavity of
$\min_i H(\pi_i)$, averaging over these permutations cannot decrease
its value. It therefore suffices to assign probabilities
$(1-p,p/4,p/4,p/4,p/4)$ to the five displayed triples. The marginals
are
\[
 \pi_1=(1-p,p/2,p/2),\qquad
 \pi_2=\pi_3=(1-p/2,p/4,p/4).
\]
Their entropies are $\log F(p)$ and $\log F(p/2)$, respectively.
Consequently $\inf_\theta\Phi_\theta(T)=B$, giving
{$W_{\mathrm I}(n)\le(2n+1)B^n$}.

For the numerical bound, note that
$(\log F)'(u)=\log(2(1-u)/u)$, so $F$ increases up to $2/3$ and
decreases thereafter. Put $u=194/445${, a rational near the
crossing $F(u)=F(2u)$}. For $p\le2u$ we have $F(p/2)\le F(u)$, while
for $p\ge2u$ we have $F(p)\le F(2u)$. Hence
\[
 B\le\max\{F(u),F(2u)\}<2.683447.
\]
The last two numerical comparisons are equivalent to the integer
inequalities
\[
 2^j(445000000)^{445}<(2683447)^{445}j^j(445-j)^{445{-j}},
 \qquad j=194,388.
\]
\end{proof}

\subsection{\texorpdfstring{{Applications of the weighted bound}}{Applications of the weighted bound}}

For $x>0$ denote by $f_k(n,x)$ the maximum of $w_x(\cF)$ over the
$k$-sunflower-free antichains on $[n]$ {and by $M_k(n,x)$ the
maximum over all $k$-sunflower-free families, where $k\ge3$ and
$n\ge0$.} We put $f_k(0,x)=1$. For antichains $\cF,\cG$ on disjoint ground
sets, their product $\{A\cup B:A\in\cF,\ B\in\cG\}$ is an antichain.
If a {$k$-}tuple in this product has equal pairwise intersections, its
projections onto both ground sets do as well, so each projection
is constant {by {Observation}~\ref{repeated}} when $\cF,\cG$ are $k$-sunflower-free. Since the weight
of the product is $w_x(\cF)w_x(\cG)$, we have
\[
 f_k(n+m,x)\ge f_k(n,x)f_k(m,x).
\]
{Since $1\le f_k(n,x)\le(1+x)^n$, Fekete's lemma applied to
$\log f_k(n,x)$ gives the limit}
\[
 C_k(x)=\lim_{n\to\infty}f_k(n,x)^{1/n}.
\]
{Taking cardinality layers gives
$f_k(n,x)\le M_k(n,x)\le(n+1)f_k(n,x)$, so $M_k(n,x)^{1/n}$
has the same limit.} For convenience, write
\[
 \mu=C_3(1),\qquad \beta_+=C_3(2),\qquad \beta_-=2C_3(1/2).
\]

{\begin{theorem}\label{ternaryweighted}
Let $\rho=\rho_3$ and let $n\ge1$. The maxima in cases III, V and VI
satisfy
\begin{align*}
 W_{\mathrm{III}}(n)
 &\le \frac{(2+\rho)^n-(1-\rho)}{\rho},\\
 W_{\mathrm V}^{(\varepsilon)}(n)
 &\le \frac{(1+2\rho)^n-(1-\rho)}{\rho}
 \qquad(\varepsilon\in\{0,1\}),\\
 W_{\mathrm{VI}}(n)
 &\le \frac{(2+\rho)^n-(1-\rho)2^n}{\rho}.
\end{align*}
The capacities are $\beta_+$ in case III, $\beta_-=2C_3(1/2)$
in both versions of case V, and $1+\mu$ in case VI.
\end{theorem}}

\begin{proof}
{Define} $\pi:Q\to\{0,1\}$ {by its ordered fibers
$(\pi^{-1}(0),\pi^{-1}(1))$.}
{
In case III the two fibers are $\{2\}$ and $\{0,1\}${, and}
in case V they are $\{1,2\}$ and $\{0\}$.}
{Put $q_i=|\pi^{-1}(i)|$ for $i=0,1$ and $x=q_1/q_0$.}
{
{This gives} $x=2$ {in case III and}
$x=1/2$ { in case V}.}
{For $u\in Q^n$, put}
$A(u)=\{i:\pi(u_i)=1\}$, and {write}
$m(A)\mathrel{{=}}{|\{u\in Q^n:A(u)=A\}|}$
for the size of the fiber over $A$. {Put $q_i=|\pi^{-1}(i)|$ for $i=0,1$ and $x=q_1/q_0$.}
{
In case III the two fibers{, in the order
$(\pi^{-1}(0),\pi^{-1}(1))$,} are $\{2\}$ and $\{0,1\}$, giving $x=2$;
in case V they are $\{1,2\}$ and $\{0\}$, giving $x=1/2$.}

{Let $\cC$ be a code in the case under consideration.}
Independently at each coordinate choose one letter uniformly from
the two-letter fiber of $\pi$. Let $\cC'$ consist of the words of
$\cC$ using only the chosen letters and the singleton letter.
Then $u\mapsto A(u)$ is injective on $\cC'$
{because each projected symbol determines its retained letter}.
On these two remaining letters the separating triples are exactly
those {$(a,b,c)$} with
$\pi({a})+\pi({b})+\pi({c})=2$.
{They have type $002$ or
$112$ in case III and type $001$ or $002$ in case V, according to
the retained letters.} Thus
$\cF=\{A(u):u\in\cC'\}$ is $3$-sunflower-free{, since a
sunflower in $\cF$ would give three distinct words of $\cC'$
without a separating coordinate}. Consequently,
\begin{align*}
 {m(A)}&\mathrel{{=}}{q_0^{n-|A|}q_1^{|A|}=q_0^n(q_1/q_0)^{|A|}},\\
 \Pr(u\in\cC')&\mathrel{{=}}{\prod_{j=1}^n\frac1{q_{\pi(u_j)}}
 =q_0^{-(n-|A(u)|)}q_1^{-|A(u)|}}=\frac1{m(A(u))},\\
 |\cC|&=\sum_{u\in\cC}m(A(u))\Pr(u\in\cC')
 =\mathbb E\sum_{A\in\cF}m(A)
 \mathrel{{\le}}{q_0^n M_3(n,q_1/q_0)}.
\end{align*}

For the converse, given {a $3$-sunflower-free family} $\cF$ take
$\cC=\{u:A(u)\in\cF\}$.
{
\[
 |\cC|=\sum_{A\in\cF}m(A)=
 \begin{cases}
 w_2(\cF),&\text{in III},\\
 2^n w_{1/2}(\cF),&\text{in V}.
 \end{cases}
\]
}
{The types with two projected ones are
$002,112,012$ in III and $001,002$ in V. All separate, so the sets
projected from an unseparated triple have equal pairwise intersections.}
If $012$ separates, the only nonconstant nonseparating columns are
$220,221$ in case III and $110,220$ in case V. {In these columns
and in constant columns, entries with the same projected value
are equal. Thus three distinct words in an unseparated triple
would project to three distinct sets forming a sunflower.}

{The full-fiber construction can fail in case V when $012$
is excluded. For $n=1$, the family $\{\varnothing,\{1\}\}$ is
$3$-sunflower-free, and its full fibers give $\{0,1,2\}$, whose
only triple of distinct words has type $012$.}

{When $012$ is excluded in case V, take $\cF$ to be a
$3$-sunflower-free antichain. In an unseparated triple the
projected sets still have equal pairwise intersections, and
therefore coincide by {{Observation}~\ref{repeated}}.
Outside the common set, any
nonconstant column on $1,2$ has type $112$ or $221$ and separates.
Hence an unseparated triple is constant}{. Taking the
appropriate maxima and using monotonicity in the separating types gives}
\[
 W_{\mathrm{III}}(n)=M_3(n,2),\qquad
 {2^n f_3(n,1/2)\le W_{\mathrm V}^{(0)}(n)}
 \mathrel{{\le}}W_{\mathrm V}^{(1)}(n)=2^n M_3(n,1/2).
\]
{Taking $n$-th roots
of these identities and inequalities gives capacity $\beta_+$
in III and $\beta_-$ in both versions of V.}

To deal with case VI, {let $Z(u)=\{i:u_i=0\}$.}
{Observe} that every nonconstant column containing
a zero separates. {If $Z(u)\ne Z(v)$, some coordinate
has a zero in one word and a nonzero symbol in the other, so every
triple containing both words is separated.} We may therefore partition a code according to {$Z(u)$}
and choose the words in each class independently.
On the remaining coordinates we have a binary code in which only
$112$ separates. Identifying the letter $1$ with membership in a set
gives
\[
 W_{\mathrm{VI}}(n)\mathrel{{=}}{\sum_{Z\subseteq[n]}s_3(n-|Z|)}
 =\sum_{j=0}^n\binom nj s_3(j).
\]

{Since $s_3(j)=M_3(j,1)${ and $s_3(j)^{1/j}\to\mu$}, for any $0<\delta<\mu$ we can choose
$c_-,c_+>0$ with $c_-(\mu-\delta)^j\le s_3(j)\le c_+(\mu+\delta)^j$
for all $j\ge0$. The binomial theorem then gives
$c_-(1+\mu-\delta)^n\le W_{\mathrm{VI}}(n)\le c_+(1+\mu+\delta)^n$.
Take $n$-th roots, let $n\to\infty$ and then let $\delta\downarrow0$.}

We can now apply Theorem~\ref{main} with $t=1/\sqrt3$ and
$x=2,1/2,1$, respectively. {The proof of Theorem~\ref{cardinality}
gives $a_3(t)\le1/2$ and $\rho_3(t)=\rho$, and $\gamma_3=\rho$.}
{For every nonempty $3$-sunflower-free family $\cF$ and every
$x\ge a_3(1/\sqrt3)$, we have
$w_x(\cM(\cF))\ge\min\{1,x^n\}$, so}
{\begin{align*}
 \rho w_x(\cF)+(1-\rho)\min\{1,x^n\}
 &\le \rho w_x(\cF)+(1-\rho)w_x(\cM(\cF))\\
 &\le (x+\rho)^n.
\end{align*}
Taking the maximum over $\cF$ gives}
\[
 {\rho M_3(n,x)\le (x+\rho)^n-(1-\rho)\min\{1,x^n\}.}
\]
{
The upper bounds for III and V therefore become
\begin{align*}
 \rho W_{\mathrm{III}}(n)
 &\le \rho M_3(n,2)\le (2+\rho)^n-(1-\rho),\\
 \rho W_{\mathrm V}^{(\varepsilon)}(n)
 &\le 2^n\rho M_3(n,1/2)\\
 &\le 2^n(1/2+\rho)^n-(1-\rho)\\
 &=(1+2\rho)^n-(1-\rho).
\end{align*}
For VI, applying the bound at $x=1$ on the $j$ nonzero coordinates
and then summing over zero sets gives
\begin{align*}
 \rho W_{\mathrm{VI}}(n)
 &\le \sum_{j=0}^n\binom nj\big((1+\rho)^j-(1-\rho)\big)\\
 &=(2+\rho)^n-(1-\rho)2^n.
\end{align*}
Dividing by $\rho$ proves the three stated estimates.
\par}
\end{proof}

{\begin{remark}\label{quadratic}
Let $g_n=\mathrm{EGZ}(3,\F_3^n,2)$ be the least length forcing
$xy+yz+zx=0$ coordinatewise on three distinct indices.
Relabel $2,0,1$ in case III as $0,1,-1$. Its nonseparating columns
solve the equation, being constant or having a single nonzero entry.
With two nonzero entries the value is their product, and for
$a,a,-a$ with $a\ne0$ it is $-a^2$. Hence an avoiding sequence has at
most two copies of each word{, since three copies of $u$
give $3u_i^2=0$ at every coordinate $i$}, and its distinct words form a case III code{,
since every triple of distinct words in the sequence has nonzero
value in at least one coordinate and such a column separates in case III}.
\[
 g_n-1\le 2W_{\mathrm{III}}(n)
 \le (2/\rho_3)(2+\rho_3)^n.
\]
In particular, $\limsup_{n\to\infty}g_n^{1/n}\le 2+\rho_3<3$,
which answers the question in~\cite[Remark~6.7]{CDF}.
\end{remark}}

{\begin{corollary}\label{ternarycor}
Let $\rho=\rho_3$ and let $n\ge1$. Then
\[
 W_{\mathrm{II}}(n)\le\frac{(1+2\rho)^n-(1-\rho)}{\rho},
 \qquad
 W_{\mathrm{IV}}(n)\le\frac{(2+\rho)^n-(1-\rho)2^n}{\rho}.
\]
The capacities in cases II and IV are at most
$\min\{\beta_+,\beta_-\}$ and $1+\mu$, respectively.
\end{corollary}}

\begin{proof}
Every separating column of case II separates also in cases III
and V with $012$ included. Similarly, adding $112$ to case IV
gives case VI after interchanging $0$ and $1$. {Thus
$W_{\mathrm{II}}(n)\le\min\{W_{\mathrm{III}}(n),W_{\mathrm V}^{(1)}(n)\}$
and $W_{\mathrm{IV}}(n)\le W_{\mathrm{VI}}(n)$. Both assertions
follow from Theorem~\ref{ternaryweighted}.}
\end{proof}

{The capacities and bounds are collected in Table~\ref{tab:capacities}.}

\begin{table}[htbp]
\centering
{\caption{Capacities and upper bounds, with $\rho=\rho_3$.}
\label{tab:capacities}
\begin{tabular}{clc}
\hline
Case & Capacity or bound & Explicit upper bound \\
\hline
I   & $\le B$                    & $2.683447$ \\
II  & $\le\min\{\beta_+,\beta_-\}$ & $1+2\rho$ \\
III & $=\beta_+$                  & $2+\rho$ \\
IV  & $\le1+\mu$                  & $2+\rho$ \\
V   & $=\beta_-=2C_3(1/2)$       & $1+2\rho$ \\
VI  & $=1+\mu$                   & $2+\rho$ \\
\hline
\end{tabular}}
\end{table}

\section*{Statement on the use of AI}
OpenAI's Astra 6.3 was used in the development of the mathematical arguments and proofs presented in this work.
All mathematical statements, proofs, bibliographic claims, and the final text were reviewed by the authors, who take full responsibility for them.

\end{document}